\documentclass[11pt,a4paper,reqno]{amsart}
\usepackage[T1]{fontenc}
\usepackage{lmodern}
\usepackage{amssymb}
\usepackage{tikz}
\usepackage[margin=28.5mm,top=26mm,bottom=26mm,headheight=14pt]{geometry}
\usepackage{microtype}
\DeclareMicrotypeSet[expansion]{bodytext}{encoding=T1,family={rm*,sf*}}
\UseMicrotypeSet[expansion]{bodytext}
\usepackage[hidelinks,bookmarksnumbered]{hyperref}
\hypersetup{
  pdftitle={A characterization of entropy-Lipschitz Gambaudo\textendash Ghys quasimorphisms},
  pdfauthor={Michael Brandenbursky}
}
\newtheorem{theorem}{Theorem}
\newtheorem{corollary}{Corollary}
\newtheorem{question}{Question}
\newtheorem{lemma}[theorem]{Lemma}
\newtheorem{proposition}[theorem]{Proposition}
\theoremstyle{remark}
\newtheorem*{remark}{Remark}
\newcommand{\Ham}{\operatorname{Ham}}
\newcommand{\Diff}{\operatorname{Diff}}
\newcommand{\PMod}{\operatorname{PMod}}
\newcommand{\MCG}{\operatorname{MCG}}
\newcommand{\Push}{\operatorname{Push}}
\newcommand{\GG}{\mathcal G}
\newcommand{\R}{\mathbb R}
\newcommand{\Z}{\mathbb Z}
\newcommand{\id}{\mathrm{id}}
\newcommand{\Aut}{\mathrm{Aut}}
\newcommand{\Ent}{\mathrm{Ent}}

\title[Entropy-Lipschitz Gambaudo--Ghys quasimorphisms]
{A characterization of entropy-Lipschitz\\ Gambaudo--Ghys quasimorphisms}
\author{Michael Brandenbursky}
\thanks{M.B. was partially supported by the Israel Science Foundation grant 823/23.}
\address{Department of Mathematics, Ben-Gurion University of the Negev, Israel}
\email{brandens@bgu.ac.il}
\date{}

\begin{document}

\begin{abstract}
Let $\Sigma$ be a disc or a closed orientable surface with area form
$\omega$. Let $\mathcal T_\Sigma$ denote $\Ham(\Sigma,\omega)$
or $\Diff_0(\Sigma,\omega)$. We prove that a
homogeneous Gambaudo--Ghys quasimorphism on $\mathcal T_\Sigma$ is
Lipschitz with respect to the topological entropy if and only if it
vanishes on all autonomous diffeomorphisms. We also give a complete
characterization of the inducing quasimorphisms on surface braid
groups in terms of their values on simple pushes.

As a corollary, for $g>1$ we obtain a new infinite-dimensional space of
entropy-Lipschitz Gambaudo--Ghys quasimorphisms on $\mathcal T_{\Sigma_g}$.
Its intersection with the space constructed by Brandenbursky and
Marcinkowski is trivial.
\end{abstract}

\maketitle

\section{Introduction}

Let $\Sigma$ be the closed disc $D$ or a closed connected oriented surface
$\Sigma_g$ of genus $g\geq 0$ equipped with an area form $\omega$.
We normalize $\omega$ so that $\int_\Sigma\omega=1$.
Denote by $\Diff(\Sigma,\omega)$ the group of diffeomorphisms
preserving $\omega$, by $\Diff_0(\Sigma,\omega)$ its identity component
and by $\Ham(\Sigma,\omega)$ the group of Hamiltonian diffeomorphisms.
We use the convention $\iota_{X_H}\omega=dH$ and denote the flow
of $X_H$ by $\phi_H^t$. On the disc all diffeomorphisms are
compactly supported in its interior. We denote by $h(f)$ the topological
entropy of $f$. All logarithms, including those in the definition of
$h(f)$, are taken to base $2$.

Gambaudo and Ghys \cite[Section~5]{GG} constructed quasimorphisms
on $\Ham(D,\omega)$ and $\Ham(S^2,\omega)$ by averaging signature
quasimorphisms over configuration spaces. The author extended this
construction to arbitrary homogeneous braid group quasimorphisms
for the disc \cite{Braid} and surfaces of positive genus
\cite{BiInv}. For the sphere see \cite{BrSh}. For $g>1$ and $n=1$
this is the construction of Polterovich \cite{Polterovich}, see
also \cite[Subsection~6.1]{GG}. A unified treatment using mapping
class groups was given in \cite{BM}. It follows from
\cite[Theorems~1.1 and~1.2, Subsections~2.1 and~5.2]{GG} that
for every $\Sigma$ as above the space of homogeneous quasimorphisms
on $\Ham(\Sigma,\omega)$ is infinite dimensional and the commutator
length is unbounded on its commutator subgroup. Recall that by
Bavard duality \cite[Theorem~2.70]{scl}, an element of the
commutator subgroup has positive stable commutator length if and
only if some homogeneous quasimorphism does not vanish on it.

On the disc the Gambaudo--Ghys construction applied to the linking
number of two strands gives, up to a nonzero multiple, the Calabi
homomorphism $\mathcal C$ \cite[p.~1604]{GG}. On the sphere Entov and Polterovich
\cite{EPcal} constructed a homogeneous quasimorphism which is
Lipschitz with respect to the Hofer metric and coincides with the
Calabi homomorphism on $\Ham(U,\omega)$ for every displaceable
disc $U\subset S^2$.

Every homogeneous Gambaudo--Ghys quasimorphism on
$\Ham(\Sigma,\omega)$ is Lipschitz with respect to the $L^1$-metric
and hence with respect to the $L^p$-metric for $1\leq p\leq\infty$.
This was proved for the disc in \cite[Theorem~2]{BLp}, for the sphere
in \cite[Corollary~1.5]{BSLp} and for all surfaces in
\cite[Corollary~1]{BMS}. In \cite[Theorem~1]{BM} Brandenbursky and
Marcinkowski constructed an infinite-dimensional space of such
quasimorphisms which are Lipschitz with respect to the topological
entropy. The Calabi homomorphism on the disc does not have
this property. Indeed, if $0\leq H\in C_c^\infty(\operatorname{int}D)$
and $H\not\equiv0$, then by \cite[Remark~2.2]{BK} and \cite{Young},
$$
 \mathcal C(\phi_H^1)=\int_D H\,\omega>0,\qquad h(\phi_H^1)=0.
$$

\subsection{A metric version of Katok's question}
For Hamiltonian diffeomorphisms of surfaces, one version of Katok's
question \cite[Problem~1]{Katok} asks whether every
$f\in\Ham(\Sigma,\omega)$ with $h(f)=0$ is a $C^0$-limit of
integrable Hamiltonian diffeomorphisms, see \cite[Sections~1 and~2]{BKh}.

In \cite[Section~5]{BKh} Brandenbursky and Khanevsky asked whether
the autonomous, integrable and entropy norms on $\Ham(\Sigma,\omega)$
are equivalent. Denote by $\Aut_\Sigma$ the set of time-one maps of autonomous
Hamiltonian flows and by $\Ent_\Sigma$ the set of Hamiltonian
diffeomorphisms of zero topological entropy. The corresponding word
norms are denoted by $\|\cdot\|_{\Aut}$ and $\|\cdot\|_{\Ent}$
respectively \cite{BK,BM}. Each norm is the least number of factors
from the corresponding set needed to write a given diffeomorphism.
Both norms are unbounded
\cite[Theorem~2]{BM}. Since $\Aut_\Sigma\subset\Ent_\Sigma$, we have
$\|f\|_{\Ent}\leq\|f\|_{\Aut}$ for every $f\in\Ham(\Sigma,\omega)$.

\begin{question}\label{q:metric}
Are the autonomous and entropy metrics on $\Ham(\Sigma,\omega)$
bi-Lipschitz equivalent?
\end{question}

Equivalently, is $\|\cdot\|_{\Aut}$ bounded on $\Ent_\Sigma$?
Indeed, if every element of $\Ent_\Sigma$ is a product of at most
$N$ autonomous diffeomorphisms, then
$\|f\|_{\Aut}\leq N\|f\|_{\Ent}$ for every $f$.
The integrable $f\in\Ent_\Sigma$ of \cite[Theorem~1]{BKh} lies
outside the $C^0$-closure of $\Aut_\Sigma$. Since $f$ is a product
of two autonomous diffeomorphisms, $\|f\|_{\Aut}=2$.

We may try to separate the two generating sets by a homogeneous quasimorphism.

\begin{question}\label{q:separate}
Does there exist a homogeneous quasimorphism on
$\Ham(\Sigma,\omega)$ which vanishes on $\Aut_\Sigma$ and
does not vanish on some $f\in\Ent_\Sigma$?
\end{question}

Let $\Phi$ be such a quasimorphism with defect $D_\Phi$ and fix
$f\in\Ent_\Sigma$ with $\Phi(f)\ne0$. Since $h(f^m)=mh(f)$ for $m\geq1$
\cite[Chapter~7]{Walters}, we have
$$
 \|f^m\|_{\Ent}=1,\qquad
 m|\Phi(f)|=|\Phi(f^m)|\leq D_\Phi\bigl(\|f^m\|_{\Aut}-1\bigr).
$$
Thus $\|f^m\|_{\Aut}$ grows at least linearly with $m$, giving a
negative answer to Question~\ref{q:metric}.

If in addition $\Phi$ is $C^0$-continuous and vanishes on all
integrable Hamiltonian diffeomorphisms, then it vanishes on their
$C^0$-closure. Thus the same $f$ also gives a negative answer to the
above version of Katok's question \cite[Remark~6]{BKh}. For $g>1$
every Polterovich quasimorphism $\GG_1(q)$ is $C^0$-continuous
\cite[Theorem~1.1(2)]{BKMS}.

\subsection{Main results}
We answer Question~\ref{q:separate} in the negative for Gambaudo--Ghys
quasimorphisms. In fact, we prove the following stronger result.

Let $\mathcal T_\Sigma$ denote either $\Ham(\Sigma,\omega)$
or $\Diff_0(\Sigma,\omega)$. By an autonomous diffeomorphism
we mean the time-one map of an autonomous Hamiltonian flow in the first
case and of an autonomous area-preserving flow in the second.
For $\Sigma\ne\Sigma_1$ let $n\geq1$ and let $q$ be a homogeneous
quasimorphism on the braid group $B_n(\Sigma)$. In the case of the
torus we always take $n>1$ and a homogeneous quasimorphism $q$ on
$B_n(\Sigma_1)/Z(B_n(\Sigma_1))$, where $Z$ denotes the center.

\begin{theorem}\label{thm:main}
Let $\GG_n(q)$ be the induced homogeneous Gambaudo--Ghys
quasimorphism on $\mathcal T_\Sigma$. The following conditions are
equivalent.
\begin{enumerate}
\item[\rm(i)] $\GG_n(q)$ vanishes on all autonomous diffeomorphisms.
\item[\rm(ii)] $\GG_n(q)$ is Lipschitz with respect to the topological entropy, i.e.,
there exists $C_q\geq0$ such that for every $f\in\mathcal T_\Sigma$
we have
$$
 |\GG_n(q)(f)|\leq C_q h(f).
$$
\end{enumerate}
\end{theorem}

In particular, a homogeneous Gambaudo--Ghys quasimorphism on
$\Ham(\Sigma,\omega)$ vanishes
on $\Aut_\Sigma$ if and only if it vanishes on $\Ent_\Sigma$.
Equivalently, the two metrics have the same Lipschitz homogeneous
Gambaudo--Ghys quasimorphisms. Indeed, both generating sets are
closed under taking powers, so a homogeneous quasimorphism Lipschitz
with respect to either metric vanishes on its generators. Conversely,
if it vanishes on the generators, multiplication by a generator
changes its value by at most its defect. Question~\ref{q:metric}
remains open.

A \emph{simple push} along an oriented simple closed curve $c$ in
$\Sigma$ is a pure braid obtained by moving one point once around $c$
while keeping the other points fixed in $\Sigma\setminus c$.
On the torus we consider the image of this braid in the quotient by
the center. Denote by $[c]$ the homology class of $c$ in $H_1(\Sigma;\Z)$.
The proof of Theorem~\ref{thm:main} yields the following characterization
of homogeneous quasimorphisms on surface braid groups.

\begin{corollary}\label{cor:pushes}
Let $\Sigma$, $n$ and $q$ be as in Theorem~\ref{thm:main}.
\begin{enumerate}
\item[\rm(i)] $\GG_n(q)$ vanishes on all autonomous diffeomorphisms
in $\Diff_0(\Sigma,\omega)$ if and only if $q$ vanishes on every
simple push. The same holds for $\Ham(\Sigma,\omega)$ in the case
of the disc, the sphere and the torus.

\item[\rm(ii)] Let $\Sigma=\Sigma_g$ with $g>1$. Then $\GG_n(q)$
vanishes on all autonomous Hamiltonian diffeomorphisms if and only
if there exists $\ell\in H^1(\Sigma_g;\R)$ such that
$$
 q(b)=\ell([c])\qquad\text{for every simple push $b$ along $c$.}
$$
\end{enumerate}
\end{corollary}

In the case of the disc, vanishing on all simple pushes is equivalent
to $q(\eta_{i,n})=0$ for every $2\leq i\leq n$, where $\eta_{i,n}$
is the braid in which the $i$-th point goes once around the first
$i-1$ points and all the other points are fixed, see
\cite[Figure~3]{Braid} and \cite[Figure~1]{BK}.

For $g>1$ denote by $Q_{\mathrm{BF}}(\mathcal T_{\Sigma_g})$ the
infinite-dimensional space of homogeneous quasimorphisms constructed
by Brandenbursky and Marcinkowski in \cite[Theorem~1]{BM}. It is
spanned by the restrictions to $\mathcal T_{\Sigma_g}$ of the
quasimorphisms on $\Diff(\Sigma_g,\omega)$ induced by
Bestvina--Fujiwara quasimorphisms on the mapping class group
$\MCG(\Sigma_g,n)$ of $\Sigma_g$ with $n\geq1$ punctures,
see \cite[Subsection~2.C, Corollary~4.2 and Subsection~5.A]{BM}.
Every quasimorphism in this space is Lipschitz with respect to the
topological entropy.

Combining the entropy estimate in the proof of
Theorem~\ref{thm:main} for $n=1$ with the constructions of
Barge--Ghys \cite{BG} and Polterovich \cite{Polterovich},
we obtain a different infinite-dimensional space of such
quasimorphisms.

\begin{corollary}\label{cor:BG}
Let $g>1$. There exists an infinite-dimensional space $V$ of
homogeneous quasimorphisms on $\mathcal T_{\Sigma_g}$ which are
Lipschitz with respect to the topological entropy. No nonzero element
of $V$ extends to a quasimorphism on $\Diff(\Sigma_g,\omega)$.
In particular,
$$
V\cap Q_{\mathrm{BF}}(\mathcal T_{\Sigma_g})=\{0\}.
$$
\end{corollary}

\subsection{Sketch of the proof of Theorem~\ref{thm:main}}
We sketch the proof of $\textup{(i)}\Rightarrow\textup{(ii)}$
for $g>1$, the most involved case. Suppose first that $\GG_n(q)$
vanishes on all autonomous diffeomorphisms in $\Diff_0(\Sigma_g,\omega)$.

\begin{enumerate}
\renewcommand{\labelenumi}{\textup{(\arabic{enumi})}}
\setlength{\itemsep}{2pt}
\item\label{step:pushes} \emph{Simple pushes.}
Let $c$ be an oriented simple closed curve on $\Sigma_g$.
We evaluate $\GG_n(q)$ on autonomous diffeomorphisms which rotate
an annular neighborhood of $c$ and are the identity outside it.
Varying the angular velocity, we show that $q$ vanishes on every
simple push (Lemmas~\ref{lem:annulus} and~\ref{lem:sep}).

\item\label{step:gg} \emph{The Gambaudo--Ghys formula.}
Fix $f\in\Diff_0(\Sigma_g,\omega)$. For almost every $x$ in the
configuration space $X=X_n(\Sigma_g)$ we follow $x$ under $m$
iterations of an area-preserving isotopy from $\id$ to $f$. Closing
the path as in Section~\ref{sec:gg} gives a pure braid $\gamma(f^m,x)$.
By formula~\eqref{eq:transfer},
$$
 \GG_n(q)(f)=\int_X\lim_{m\to\infty}\frac{q(\gamma(f^m,x))}{m}\,\omega^n,
 \qquad\omega^n(X)=1.
$$
Thus it suffices to show that
$\lim_{m\to\infty}|q(\gamma(f^m,x))|/m\leq C h(f)$ for almost every
$x$, where $C$ depends only on $\Sigma_g$, $n$ and $q$.

\item\label{step:intersections} \emph{Intersection numbers.}
Choose a fixed point $p$ of $f$ with contractible trajectory and a
configuration $z=(z_1,\ldots,z_n)$ disjoint from $p$. Puncture $\Sigma_g$ at
$z_1,\ldots,z_n,p$. Let $K_p$ be the kernel of the homomorphism
of pure mapping class groups which forgets all punctures except $p$.
By the Birman exact sequence,
$K_p\cong P_n(\Sigma_g\setminus\{p\})$. Forgetting $p$
induces a surjective homomorphism
$F:K_p\to P_n(\Sigma_g)$. Put $\psi=q\circ F$.
Since $F$ sends each simple push of $z_i$ to a simple push along
the same curve, $\psi$ vanishes on all such pushes by step~\textup{(\ref{step:pushes})}.
Let $\mu$ consist of the pants curves and their transverse curves
as in Subsection~\ref{subsec:intersections}. Denote by $\iota$ the total
geometric intersection number. Proposition~\ref{prop:relative} gives
$$
 |\psi(b)|\leq C\bigl(1+\log(1+\iota(\mu,b\mu))\bigr),\qquad b\in K_p.
$$

\item \emph{The entropy estimate.}
Let $h_x$ be as in Subsection~\ref{subsec:birman}, so that
$h_x(z)=x$ and $h_x(p)=p$. For almost every $x$ and every $m\geq1$,
$$
[h_{f^m(x)}^{-1}\circ f^m\circ h_x]\in K_p.
$$
Indeed, after forgetting $z_1,\ldots,z_n$, the above mapping class
coincides with that of $f^m$ relative to $p$, since the isotopies
defining $h_x$ and $h_{f^m(x)}$ fix $p$. Since the trajectory
of $p$ is contractible, the Birman exact sequence implies that
$f$ is isotopic to $\id$ relative to $p$.
By \eqref{eq:closing} and \eqref{eq:lift} there exist $m_j\to\infty$
such that $f^{m_j}(x)\to x$ and
$$
q(\gamma(f^{m_j},x))
=\psi\bigl([h_{f^{m_j}(x)}^{-1}\circ f^{m_j}\circ h_x]\bigr).
$$
Let $l(\beta)$ be the length of $\beta$. Since
$h_{f^{m_j}(x)}^{-1}\to h_x^{-1}$ in $C^1$,
\cite[Lemma~3.2]{BM} gives
$$
\iota\bigl(\mu,[h_{f^{m_j}(x)}^{-1}\circ f^{m_j}\circ h_x]\mu\bigr)
\leq C_x\max_{\beta\in\mu}l\bigl(f^{m_j}(h_x(\beta))\bigr).
$$
By Yomdin's theorem \cite[Theorem~1.4]{Yomdin}, for every $\beta\in\mu$,
$$
\limsup_{m\to\infty}\frac{1}{m}\log l\bigl(f^m(h_x(\beta))\bigr)\leq h(f).
$$
Since $\mu$ is finite, dividing the estimate in step~\textup{(\ref{step:intersections})}
by $m_j$ and passing to the limit gives
$$
\lim_{m\to\infty}\frac{|q(\gamma(f^m,x))|}{m}\leq C\limsup_{j\to\infty}
\frac{\log\Bigl(1+\iota\bigl(\mu,[h_{f^{m_j}(x)}^{-1}\circ f^{m_j}\circ h_x]\mu\bigr)\Bigr)}{m_j}
\leq C h(f).
$$
Integrating over $X$ as in step~\textup{(\ref{step:gg})} gives $|\GG_n(q)(f)|\leq C h(f)$.
\end{enumerate}

In the Hamiltonian case we show that there exists
$\ell\in H^1(\Sigma_g;\R)$ such that $q(b)=\ell([c])$ for every
simple push $b$ along $c$.
Subtracting the corresponding linear combination of the coordinates
of the Calabi homomorphism leaves the restriction of $\GG_n(q)$ to
$\Ham(\Sigma_g,\omega)$ unchanged and reduces the proof to the above
case, see Subsection~\ref{subsec:ham}.

\medskip
\noindent\textbf{Acknowledgments.} The author acknowledges the support of Israel Science
Foundation grant 823/23 and thanks the Department of Mathematics at
Ben-Gurion University of the Negev for excellent working conditions.
The research direction, the main idea and the statements of the main
theorem and the corollaries are due to the author. The author used
ChatGPT for assistance with the proofs of
Lemma~\ref{lem:intersection} and Proposition~\ref{prop:relative},
for checking arguments and references, and for editorial revisions.

\section{The Gambaudo--Ghys construction}\label{sec:gg}

We follow the notation of \cite[Subsections~2.A--2.C]{BM} and
\cite[Subsection~2.4]{Bounded}. Let $\Gamma$ be a group. A function
$q:\Gamma\to\R$ is a quasimorphism if its defect $D_q$ is finite, i.e.,
$$
D_q=\sup_{a,b\in \Gamma}|q(ab)-q(a)-q(b)|<\infty.
$$
It is homogeneous if $q(a^m)=mq(a)$ for every $a\in \Gamma$
and $m\in\Z$. We denote by $Q(\Gamma)$ the vector space of homogeneous
quasimorphisms on $\Gamma$. Recall that a homogeneous quasimorphism is
constant on conjugacy classes and is a homomorphism on every abelian
subgroup \cite[Section~2.2]{scl}.

Let $X=X_n(\Sigma)$ be the configuration space of ordered $n$-tuples
of distinct points in the interior of $\Sigma$. We fix
$z=(z_1,\ldots,z_n)\in X$ and put $Z=\{z_1,\ldots,z_n\}$.
Identifying $X/S_n$ with the space of unordered configurations
of $n$ distinct points in the interior of $\Sigma$, we have
$$
 P_n(\Sigma)=\pi_1(X,z),\qquad B_n(\Sigma)=\pi_1(X/S_n,Z).
$$
We identify $P_n(\Sigma)$ with the subgroup of pure braids in
$B_n(\Sigma)$. On the torus we evaluate $q$ after projecting to
the quotient by the center. The diagonal action of $\mathcal T_\Sigma$ on $X$ preserves
the product measure $\omega^n$ and $\omega^n(X)=1$.

Let $\{f_t\}_{t\in[0,1]}$ be an isotopy in $\mathcal T_\Sigma$ from $\id$ to $f$,
which is Hamiltonian if $\mathcal T_\Sigma=\Ham(\Sigma,\omega)$.
For almost every $x\in X$ let $s_x$ be the short path
from $z$ to $x$ as in \cite[Subsubsection~1.2.4]{BMS}. Following
\cite[Section~2]{BKMS}, we read concatenation of paths from right to left.
As in \cite[Subsubsection~2.B.1]{BM}, we put
$$
\gamma(f,x)=\gamma_{\Sigma,n}(f,x)=[s_{f(x)}^{-1}*\{f_t(x)\}*s_x]\in P_n(\Sigma).
$$
For $\gamma(f^m,x)$ we concatenate the paths
$\{f_t f^j\}_{t\in[0,1]}$, $j=0,\ldots,m-1$, in this order.

By \cite[Subsubsection~1.2.4, Step~3]{BMS}, the function
$x\mapsto q(\gamma(f,x))$ is integrable. The cocycle identity
$\gamma(f^{m+k},x)=\gamma(f^k,f^m(x))\gamma(f^m,x)$
and the defect inequality imply that $q(\gamma(f^m,x))+D_q$ is
subadditive and $\|q(\gamma(f^m,\cdot))\|_{L^1}=O(m)$.
As in the proof of \cite[Lemma~6]{Bounded}, Kingman's theorem
\cite[Theorem~5]{Kingman} gives convergence of $q(\gamma(f^m,x))/m$
almost everywhere and in $L^1(X,\omega^n)$. Thus the homogeneous
Gambaudo--Ghys quasimorphism is given by
\begin{equation}\label{eq:transfer}
 \GG_n(q)(f)
 =\lim_{m\to\infty}\frac{1}{m}\int_X q(\gamma(f^m,x))\,\omega^n
 =\int_X\lim_{m\to\infty}\frac{q(\gamma(f^m,x))}{m}\,\omega^n .
\end{equation}
For $\Sigma\ne\Sigma_1$ formula~\eqref{eq:transfer} is independent
of the isotopy by \cite[Remark~1.2.2]{BMS}. On the torus the
class of $\gamma(f,x)$ modulo the center is independent of the
isotopy by the Birman exact sequence \cite[Theorem~2.4]{Kimura}.
The construction is linear in $q$, and for $q$ as in
Theorem~\ref{thm:main} the map on $\Ham(\Sigma,\omega)$ is the
restriction of the one on $\Diff_0(\Sigma,\omega)$.

\emph{Changing the closing paths.} Let $a_x$ be a measurable family
of paths from $z$ to $x$. Denote by $\gamma_a(f^m,x)$ the braid
obtained using these paths instead of the short paths $s_x$.
Put $d(x)=[a_x^{-1}*s_x]$. Then
$$
 \gamma_a(f^m,x)=d(f^m(x))\gamma(f^m,x)d(x)^{-1}.
$$
Apply the Poincar\'e recurrence theorem \cite[Chapter~1]{Walters} to
the sets $d^{-1}(b)\cap U$, where $b\in P_n(\Sigma)$ and $U$
ranges over a countable basis of $X$. For almost every $x$ there
exist $m_j\to\infty$ such that $f^{m_j}(x)\to x$ and
$d(f^{m_j}(x))=d(x)$. By conjugation invariance,
\begin{equation}\label{eq:closing}
 q(\gamma_a(f^{m_j},x))=q(\gamma(f^{m_j},x))\qquad\text{for every }j.
\end{equation}
Hence by \eqref{eq:transfer} the homogeneous Gambaudo--Ghys
quasimorphism $\GG_n(q)$ is independent of the choice of closing
paths for which the construction is defined. We may also change $z$,
transporting $q$ along a path between the two base configurations.
Different choices of this path differ by conjugation.

\emph{Forgetting strands.} Let $\rho:P_N(\Sigma)\to P_n(\Sigma)$
forget all but $n$ of the $N$ strands. If $r\in Q(P_n(\Sigma))$
and $\GG_n(r)$ is defined, formula~\eqref{eq:transfer} gives
\begin{equation}\label{eq:forget}
 \GG_N(r\circ\rho)=\GG_n(r),\qquad D_{r\circ\rho}\leq D_r .
\end{equation}
Indeed, let $\pi:X_N(\Sigma)\to X_n(\Sigma)$ be the corresponding
projection. The equality follows from the preceding argument
applied to the paths $\pi\circ s_x$ and $s_{\pi(x)}$, since
$\pi_*(\omega^N)=\omega^n$.

\emph{Homomorphisms.} If $\lambda:P_n(\Sigma)\to\R$ is a homomorphism,
then so is $\GG_n(\lambda)$ on $\Ham(\Sigma,\omega)$. 
For closed $\Sigma$ it is
therefore zero since $\Ham(\Sigma,\omega)$ is perfect \cite{Banyaga}.

\section{Autonomous diffeomorphisms and simple closed curves}

Let $c:\R/\Z\to\Sigma$ be an oriented simple closed curve in the
interior of $\Sigma$. Let point $x=(c(0),x_2,\ldots,x_n)\in X$, where
$x_i\notin c$ for $i\geq2$. We call the braid represented by
$$
p_{c,x}(t)=(c(t),x_2,\ldots,x_n)
$$
a \emph{simple push} along $c$. Here we identify $\pi_1(X,x)$
with $P_n(\Sigma)$ by a path $a_x$ from $z$ to $x$. We also
allow any of the $n$ points to be the moving point.

If $c$ is nonseparating, set $w(c)=q([a_x^{-1}*p_{c,x}*a_x])$.
If $c$ is separating, fix a component of $\Sigma\setminus c$ and
denote by $w_j(c)$ the same value when exactly $j$ of the remaining
points belong to this component. These numbers are well defined.
Indeed, changing $a_x$ conjugates the braid. Moving the stationary
points in their respective components gives a free homotopy of loops
in $X$. Relabeling the points conjugates the braid in $B_n(\Sigma)$
and hence does not change its value under $q$.
In particular the values do not change under an isotopy of $c$ in
$\Sigma$.

If $c$ separates, let $U$ be the chosen component of $\Sigma\setminus c$
and put $a=\int_U\omega$. Otherwise put $a=0$. By Weinstein's tubular
neighborhood theorem \cite[Theorem~2.10]{CdS}, we may choose an annular
neighborhood $A$ of $c$ with coordinates $(\theta,t)$ such that
$$
A=(\R/\Z)\times I,\qquad I=(a-\varepsilon,a+\varepsilon),\qquad c=(\R/\Z)\times\{a\}.
$$
Here $\theta$ increases in the direction of $c$ and the area measure
is $d\theta\,dt$. If $c$ separates, we take $I\subset(0,1)$ and
$U\cap A=(\R/\Z)\times(a-\varepsilon,a)$. Thus the area on the chosen
side of $(\R/\Z)\times\{t\}$ is $a+\int_a^t\int_0^1 d\theta\,du=t$.
If $c$ is nonseparating, we choose the sign of $t$ so that
$\omega=d\theta\wedge dt$.

Let $v\in C_c^\infty(I)$ and consider the flow
$$
f_s(\theta,t)=(\theta+s v(t),t)\quad\text{on } A,\qquad f_s=\id\quad\text{on }\Sigma\setminus A .
$$
Put
$$
P_c(t)=
\begin{cases}
\displaystyle\sum_{j=0}^{n-1}\binom{n-1}{j}w_j(c)t^j(1-t)^{n-1-j},
&c\text{ separating},\\[4pt]
w(c),&c\text{ nonseparating}.
\end{cases}
$$

\begin{lemma}\label{lem:annulus}
For every $v\in C_c^\infty(I)$ the quasimorphism $\GG_n(q)$ on
$\Diff_0(\Sigma,\omega)$ satisfies
\begin{equation}\label{eq:collars}
\GG_n(q)(f_1)=n\int_I v(t)P_c(t)\,dt .
\end{equation}
\end{lemma}

\begin{proof}
For $x_r\in A$ write $x_r=(\theta_r,t_r)$, where
$0\leq\theta_r<1$. For almost every $x\in X$ the points in $A$ lie
on distinct level circles. Let $y$ be the configuration obtained
from $x$ by replacing each $\theta_r$ by zero. The same configuration
is obtained from $f_s(x)$ for every $s$.
Choose a path from $z$ to $y$ depending measurably on $y$.
For instance, cover $X$ by a countable family of coordinate balls,
join $z$ to the center of the first ball containing $y$ by a fixed
path, and then join the center to $y$ by a segment in this chart.
To obtain $a_x$, follow this path and then move each angle from
$0$ to $\theta_r$. Denote by $\gamma_a(f_1^m,x)$ the braid obtained
using these closing paths.

For $x_r\in A$ let $\beta_r$ be the simple push of $y_r$ along
its level circle, based at $z$ using the path just chosen. These
braids commute since the level circles are disjoint.
The lift of the $r$-th angle starting at zero
ends at $\theta_r+m v(t_r)$ before closing the braid. The closing
arc subtracts the fractional part of this number. Thus
$$
\gamma_a(f_1^m,x)=\prod_{r:\,x_r\in A}\beta_r^{\lfloor\theta_r+m v(t_r)\rfloor}.
$$
Computing the limit in \eqref{eq:transfer} along the subsequence in
\eqref{eq:closing} and using additivity on commuting elements, we obtain
$$
\lim_{m\to\infty}\frac{q(\gamma(f_1^m,x))}{m}=\sum_{r:\,x_r\in A}v(t_r)\,q(\beta_r).
$$

Let us first consider the case of the disc. Let $U$ be the disc
bounded by $c$ and orient $c$ as in the definition of $\eta_{i,n}$.
If the level circle through $x_r=(\theta,t)\in A$ encloses
exactly $i-1$ other points, then $\beta_r$ is conjugate in $B_n(D)$
to $\eta_{i,n}$. If it encloses no other points, then $\beta_r=1$.
Thus $w_0(c)=0$ and $w_{i-1}(c)=q(\eta_{i,n})$ for
$2\leq i\leq n$.

There are $n$ choices for the moving point and $\binom{n-1}{i-1}$
choices for the points inside its level circle. For each such choice
the $i-1$ points inside vary in a disc of area $t$ and the $n-i$
points outside vary in its complement of area $1-t$. Hence, integrating
over $X$ and using $n\binom{n-1}{i-1}=i\binom ni$, we obtain
$$
\GG_n(q)(f_1)=\int_I v(t)\sum_{i=2}^n i\binom ni q(\eta_{i,n})\,t^{i-1}(1-t)^{n-i}\,dt.
$$
This is \eqref{eq:collars} for the disc. The same coefficients occur
on each open edge of the Reeb graph of a Morse-type Hamiltonian in
\cite[Subsection~4.2, Theorem~4.5]{Braid}. In the notation of that
paper the action coordinate $J$ satisfies $t=2J$, since the
enclosed area is $2\pi J$ and the area of the disc is $\pi$.

We now prove the formula for any surface, orientation of $c$ and
choice of side. Fix $x_r=(\theta,t)\in A$. If $c$ separates, the set of
configurations of the other $n-1$ points with exactly $j$ points
on the chosen side of $(\R/\Z)\times\{t\}$ has measure
$\binom{n-1}{j}t^j(1-t)^{n-1-j}$, since the two sides have areas
$t$ and $1-t$.
On this set $q(\beta_r)=w_j(c)$. If $c$ is nonseparating,
then $q(\beta_r)=w(c)$. Hence the integral of $q(\beta_r)$
over the remaining coordinates equals $P_c(t)$.
Integrating over $X$ and summing the $n$ equal contributions
gives \eqref{eq:collars}.
\end{proof}

\begin{lemma}\label{lem:sep}
Suppose that $\GG_n(q)$ vanishes on all autonomous diffeomorphisms
in $\mathcal T_\Sigma$. Then $q$ vanishes on every simple push along
a separating curve. If $\mathcal T_\Sigma=\Diff_0(\Sigma,\omega)$ or
$\Sigma=\Sigma_1$, then $q$ vanishes on every simple push.
\end{lemma}

\begin{proof}
Let $c$ be an oriented simple closed curve.
If $c$ separates, the flow is Hamiltonian for every $v\in C_c^\infty(I)$.
Indeed, a primitive of $\iota_{v(t)\partial_\theta}\omega=\pm v(t)\,dt$
on $A$ extends by constants to $\Sigma$. On the disc we choose the
primitive which is zero near the boundary. Thus in either group
$$
 0=\GG_n(q)(f_1)=n\int_I v(t)P_c(t)\,dt
 \qquad\text{for every } v\in C_c^\infty(I).
$$
Hence $P_c$ vanishes on $I$ and is identically zero. If $j$ were
the least index with $w_j(c)\ne0$, the coefficient of $t^j$ in
$P_c$ would be $\binom{n-1}{j}w_j(c)\ne0$, a contradiction.

Suppose that $c$ is nonseparating. For $\Diff_0(\Sigma,\omega)$
choose $v$ with $\int_I v(t)\,dt=1$. By Lemma~\ref{lem:annulus},
$$
 0=\GG_n(q)(f_1)=n w(c).
$$

On the torus choose coordinates in which $c$ is horizontal
\cite[Propositions~1.5 and~1.10]{FM} and place the $n$ points on distinct
horizontal circles. The corresponding simple pushes commute and
their product is represented by simultaneous horizontal translation
through one period. It is trivial in $B_n(\Sigma_1)/Z(B_n(\Sigma_1))$
\cite[Proposition~4.2]{PR}. Each has value $w(c)$, so $n w(c)=0$.
\end{proof}

\section{Proof of Theorem~\ref{thm:main}}

By Young's theorem \cite{Young}, the time-one map of a flow on a
closed surface has zero topological entropy. In the case of the disc
we extend the flow by the identity to the sphere. This proves
\textup{(ii)}$\Rightarrow$\textup{(i)}.
We first prove \textup{(i)}$\Rightarrow$\textup{(ii)} for
$\Diff_0(\Sigma,\omega)$. By Lemma~\ref{lem:sep} it suffices to prove
the entropy estimate under the assumption that $q$ vanishes on all
simple pushes. We use only the restriction of $q$ to $P_n(\Sigma)$.

\subsection{The Birman homomorphism}\label{subsec:birman}

Denote by $\MCG(\Sigma,n)$ the mapping class group of
orientation-preserving diffeomorphisms of $\Sigma$ preserving $Z$
setwise and fixing the boundary pointwise. As in
\cite[Subsection~2.B]{BM} put
$$
 K(\Sigma,n)=\ker\bigl(\MCG(\Sigma,n)\longrightarrow\MCG(\Sigma)\bigr),
$$
where the homomorphism forgets the punctures.
We use the Birman homomorphism $\Push:B_n(\Sigma)\to K(\Sigma,n)$
of \cite[Subsection~2.4]{Bounded}. It sends a braid to the class of
the endpoint of an isotopy from $\id$ tracing that braid on $Z$.
If $\Sigma=D$, cap $D$ by a
once-punctured disc with puncture $p$, extend all maps by the identity
and compose $\Push$ with capping.
Denote by $S$ the underlying closed surface on which we consider
mapping classes and intersection numbers, i.e., $S=S^2$ if
$\Sigma=D$ and $S=\Sigma$ otherwise.

For $g>1$ the Birman homomorphism is an isomorphism. On the torus
it induces an isomorphism
$B_n(\Sigma_1)/Z(B_n(\Sigma_1))\cong K(\Sigma_1,n)$
\cite[Theorem~2.4]{Kimura}. On the sphere the kernel is finite and
central \cite[Subsection~9.1.4]{FM}. For the disc the kernel of
the composition with capping is generated by the boundary twist
\cite[Proposition~3.19]{FM}. Placing the points on distinct concentric
circles and rotating them once expresses this twist or its inverse
as a product of commuting simple pushes. Thus in all cases
$\ker\Push$ is central and $q$ vanishes on it. Since $q$ is
additive on commuting elements, $q(\beta)=q(\beta')$ whenever
$\Push(\beta)=\Push(\beta')$.

Fix $f\in\Diff_0(\Sigma,\omega)$ and an area-preserving isotopy $f_t$
from $\id$ to $f$.
For $\Sigma=S^2$ or $\Sigma_1$ take $p=z_n$. For $g>1$
choose a fixed point $p$ of $f$ with $\{f_t(p)\}$ contractible
\cite[p.~93]{LeCalvez}, changing $z$ if necessary so that $p\notin Z$.
In this last case, since the loop $\alpha(t)=f_t(p)$ is
contractible, we have $[f]=\Push([\alpha])=1$ in $\MCG(S,1)$
by the definition of the Birman homomorphism.

Put $Y=Z\cup\{p\}$. Then $|Y|=n$ if $\Sigma=S^2$ or $\Sigma=\Sigma_1$,
and $|Y|=n+1$ otherwise. Denote by $\PMod(S,|Y|)$ the pure mapping
class group, i.e., the subgroup of $\MCG(S,|Y|)$ fixing each point
of $Y$. If $S=S^2$ and $|Y|\leq3$, then $\PMod(S,|Y|)$ is trivial
\cite[Section~2.2]{FM}. Thus $\Push(P_n(\Sigma))$ is trivial,
so $q|_{P_n(\Sigma)}=0$ and $\GG_n(q)=0$. Thus when $S=S^2$
it remains to consider $|Y|\geq4$.

Let $\pi_p:\PMod(S,|Y|)\to\MCG(S,1)$ forget all punctures except $p$
and put $K_p=\ker\pi_p$. For $g>1$ the Birman exact sequence
identifies $K_p$ with $P_n(\Sigma_g\setminus\{p\})$
\cite[Subsection~9.1.4]{FM}. Forgetting $p$ gives a surjection
$F:K_p\to\Push(P_n(\Sigma_g))\cong P_n(\Sigma_g)$ induced by the
inclusion $\Sigma_g\setminus\{p\}\hookrightarrow\Sigma_g$.
Indeed, we may perturb the strands of any braid to avoid $p$.
In the remaining three cases we have
$$
K_p=\Push(P_n(\Sigma))\cong P_n(\Sigma)/Z(P_n(\Sigma))
$$
and we take $F=\id$.

For the disc, $K_p=\PMod(S^2,n+1)$ since $\MCG(S^2,1)=1$
\cite[Subsection~2.2.1]{FM}. Before capping, the Birman
homomorphism identifies $P_n(D)$ with $\PMod(D,n)$.
Capping the boundary of $D$ by a disc with puncture $p$
gives a surjection onto $\PMod(S^2,n+1)$ whose kernel is
$Z(P_n(D))\cong\Z$, generated by the full twist
\cite[Proposition~3.19 and Sections~9.2 and~9.3]{FM}.

For the sphere, $K_p=\PMod(S^2,n)$ for the same reason.
The restriction of the Birman homomorphism to $P_n(S^2)$
is surjective onto $K_p$ and has kernel
$Z(P_n(S^2))\cong\Z/2\Z$, generated by the full twist
\cite[Theorem~2.4 and Subsection~5.2]{Kimura}.

On the torus the forgetful homomorphism
$\MCG(\Sigma_1,1)\to\MCG(\Sigma_1)$ is an isomorphism
\cite[Subsection~2.2.4]{FM}. Thus $K_p$ is also the kernel
of the homomorphism $\PMod(\Sigma_1,n)\to\MCG(\Sigma_1)$
which forgets all punctures. The claim follows from
\cite[Theorem~2.4]{Kimura}, since
$Z(P_n(\Sigma_1))=Z(B_n(\Sigma_1))\cong\Z^2$
\cite[proof of Proposition~4.2]{PR}.

As in \cite[Subsections~2.A--2.B]{BM}, choose a $C^1$-continuous
family of diffeomorphisms $x\mapsto h_x$ on an open set
$\Omega_n\subset X$ of full measure, with $h_x(z)=x$. The isotopies
from $\id$ to $h_x$ are supported in an open $2$-cell of full measure.
For $g>1$ we choose this cell disjoint from $p$.
Let $a_x$ be the path traced by $z$ under the isotopy from $\id$
to $h_x$. Denote by $\gamma_a(f^m,x)$ the braid obtained using
these paths instead of the short paths $s_x$.
For almost every $x$ and every $m\geq1$ we have
$$
 [h_{f^m(x)}^{-1}\circ f^m\circ h_x]\in K_p.
$$

Indeed, the above diffeomorphism fixes $Z$ pointwise. For $g>1$
the isotopies defining $h_x$ and $h_{f^m(x)}$ fix $p$. Hence
$\pi_p\bigl([h_{f^m(x)}^{-1}\circ f^m\circ h_x]\bigr)=[f]^m=1$
in $\MCG(S,1)$. In the remaining cases the composition is
isotopic to $\id$ after forgetting all punctures, which suffices
by the above description of $K_p$.

We now forget $p$ if $g>1$. Denote by $h_{x,t}$ the isotopy
from $\id$ to $h_x$, so that $a_x(t)=h_{x,t}(z)$.
Concatenate $h_{x,t}$, the iterated isotopy from $\id$ to $f^m$
composed on the right with $h_x$, and the isotopy
$t\longmapsto h_{f^m(x),1-t}\circ h_{f^m(x)}^{-1}\circ f^m\circ h_x$.
The resulting isotopy starts at $\id$ and ends at
$h_{f^m(x)}^{-1}\circ f^m\circ h_x$. The trajectory of $z$
is the concatenation of $a_x$, the trajectory of $x$ under
the iterated isotopy to $f^m$, and $a_{f^m(x)}^{-1}$.
Hence, by the definition of the Birman homomorphism,
$$
F\bigl([h_{f^m(x)}^{-1}\circ f^m\circ h_x]\bigr)=\Push(\gamma_a(f^m,x)).
$$

For $b\in K_p$ choose $\beta\in P_n(\Sigma)$ such that
$F(b)=\Push(\beta)$ and put $\psi(b)=q(\beta)$. This is well
defined since $q$ is constant on the cosets of $\ker\Push$. Since $F$ and $\Push$ are
homomorphisms, $\psi\in Q(K_p)$ and $D_\psi\leq D_q$. By definition,
\begin{equation}\label{eq:lift}
 \psi\bigl([h_{f^m(x)}^{-1}\circ f^m\circ h_x]\bigr)
 =q(\gamma_a(f^m,x)).
\end{equation}
If $b$ is a simple push of a point of $Y\setminus\{p\}$,
then $F(b)=\Push(\beta)$ for the simple push $\beta$ along the same
curve in $\Sigma$, where for the disc we identify $S^2\setminus\{p\}$
with the interior of $D$.
Thus $\psi(b)=q(\beta)=0$ by assumption.
We estimate the left-hand side of \eqref{eq:lift} in terms of the
intersection numbers of a fixed family of curves in $S\setminus Y$
with their images under $h_{f^m(x)}^{-1}\circ f^m\circ h_x$.

\subsection{Mapping classes and intersection numbers}\label{subsec:intersections}

Denote by $g$ the genus of $S$. We regard the points of $Y$
as punctures of $S$ and denote by $\iota$ the geometric
intersection number in $S\setminus Y$. Fix a pants decomposition $P$ of $S\setminus Y$. For each $\alpha\in P$
choose a simple closed curve $t_\alpha$ which intersects $\alpha$
transversely and is disjoint from every other curve of $P$. We choose
$t_\alpha$ so that $\iota(\alpha,t_\alpha)=1$ if both sides of
$\alpha$ belong to the same pair of pants and $\iota(\alpha,t_\alpha)=2$
otherwise \cite[Subsection~2.5]{MMII}.
Put
$$
\mu=P\cup\{t_\alpha:\alpha\in P\},\qquad
\iota(\mu,b\mu)=\sum_{\alpha,\beta\in\mu}\iota(\alpha,b(\beta)),
$$
where $b\mu=\{b(\beta):\beta\in\mu\}$ for $b\in\PMod(S,|Y|)$.
In each such system we keep track of the pants curves and of
the transverse curve associated to each of them.
For the disc with three strands and the sphere with four strands,
$S\setminus Y$ is the four-punctured sphere and $\mu$ consists of two curves
with geometric intersection number two.

\begin{lemma}\label{lem:intersection}
Let $\mu$ be as above. There exist a finite set $\mathcal D$
of simple closed curves in $S\setminus Y$ and a constant $C_\mu>0$
such that every $b\in\PMod(S,|Y|)$ can be written as
\begin{equation}\label{eq:twistword}
b=T_{c_1}^{k_1}\cdots T_{c_N}^{k_N},\qquad c_i\in\mathcal D,\quad
N\leq C_\mu\bigl(1+\log(1+\iota(\mu,b\mu))\bigr),
\end{equation}
where $T_c$ denotes the Dehn twist about $c$ and $k_i\in\Z$.
\end{lemma}

\begin{proof}
By \cite[Proposition~5.4]{Rafi} and
\cite[Corollary~D]{CR} there is a sequence of systems of curves
$$
\mu=\mu_0,\ldots,\mu_s=b\mu,\qquad s\leq C\bigl(1+\log(1+\iota(\mu,b\mu))\bigr).
$$
For each $0\leq i<s$ either
$\mu_{i+1}=T_{\alpha_i}^{m_i}\mu_i$, where $\alpha_i$ is a
pants curve of $\mu_i$, or $(\mu_i,\mu_{i+1})$ belongs to one
of finitely many fixed $\MCG(S,|Y|)$-orbits
\cite[proof of Lemma~5.6]{Rafi}. To bound $s$, compare the sums
over nonannular subsurfaces in \cite[Equation~(18)]{Rafi} and
\cite[Corollary~D]{CR}. By \cite[Remark~5.5]{Rafi} we may choose
the constant in the first sum large enough that every term omitted
in the second sum is also omitted in the first.

Since $\PMod(S,|Y|)$ has finite index in $\MCG(S,|Y|)$,
all possible pairs in the second case, as $b$ varies, belong
to finitely many $\PMod(S,|Y|)$-orbits. Fix representatives
$(\nu_1,\eta_1),\ldots,(\nu_k,\eta_k)$ of these orbits and put
$$
\mathcal F=\{\mu,\nu_1,\eta_1,\ldots,\nu_k,\eta_k\}
$$
and
$$
H=\{h\in\PMod(S,|Y|):h(\nu)=\eta\text{ for some }\nu,\eta\in\mathcal F\}.
$$
Since $\mathcal F$ is finite and each system of curves has
finite stabilizer \cite[Subsection~7.1]{MMII}, $H$ is finite.
Both $\mathcal F$ and $H$ are independent of $b$.
Starting with $g_0=\id$, choose $g_i\in\PMod(S,|Y|)$
successively so that $g_i^{-1}\mu_i\in\mathcal F$.

In the first case put $g_{i+1}=T_{\alpha_i}^{m_i}g_i$. Then
$$
g_{i+1}^{-1}\mu_{i+1}=g_i^{-1}\mu_i,\qquad
g_i^{-1}g_{i+1}=T_{g_i^{-1}(\alpha_i)}^{m_i}.
$$
In the second case choose $g_{i+1}$ such that for some
$1\leq j\leq k$,
$$
g_{i+1}^{-1}\mu_i=\nu_j,\qquad g_{i+1}^{-1}\mu_{i+1}=\eta_j.
$$
Then $g_i^{-1}g_{i+1}\in H$ since it sends $\nu_j$ to
$g_i^{-1}\mu_i$. Although $g_s$ need not equal $b$, we have
$g_s^{-1}b\in H$ since
$(g_s^{-1}b)\mu=g_s^{-1}\mu_s\in\mathcal F$.

By \cite[Theorems~4.9 and~4.11]{FM} there exists a finite
set $\mathcal D_0$ of simple closed curves in $S\setminus Y$
such that
$$
\PMod(S,|Y|)=\langle T_c\mid c\in\mathcal D_0\rangle.
$$
Since $H$ is finite, there exists $L\geq1$ such that every
$h\in H$ is a product of at most $L$ elements of
$\{T_c^{\pm1}\mid c\in\mathcal D_0\}$.

For $\nu\in\mathcal F$ denote by $P_\nu$ the set of pants
curves of $\nu$. Put
$$
\mathcal D=\mathcal D_0\cup\bigcup_{\nu\in\mathcal F}P_\nu.
$$
Both $\mathcal D$ and $L$ are independent of $b$.
Since $g_0=\id$, we have
$$
b=\biggl(\prod_{i=0}^{s-1}g_i^{-1}g_{i+1}\biggr)g_s^{-1}b.
$$
In the first case $g_i^{-1}(\alpha_i)$ is a pants curve of
$g_i^{-1}\mu_i\in\mathcal F$ and hence belongs to $\mathcal D$.
Thus $g_i^{-1}g_{i+1}=T_{g_i^{-1}(\alpha_i)}^{m_i}$ is already
a power of a Dehn twist about a curve in $\mathcal D$.
In the second case $g_i^{-1}g_{i+1}\in H$ and hence is a
product of at most $L$ Dehn twists and their inverses about
curves in $\mathcal D_0$. The same holds for $g_s^{-1}b$.
Consequently,
$$
N\leq L(s+1)\leq C_\mu\bigl(1+\log(1+\iota(\mu,b\mu))\bigr).
$$
This proves \eqref{eq:twistword}.
\end{proof}

The individual twists in \eqref{eq:twistword} need not belong to
$K_p$. We will compare successive products in $K_p$ which differ
in a single factor.

\begin{proposition}\label{prop:relative}
Let $\mu$ be as in Lemma~\ref{lem:intersection}. Suppose that
$\psi\in Q(K_p)$ vanishes on every simple push of
$z_i\in Y\setminus\{p\}$ along an oriented simple closed curve
$c\subset S$ such that $c\cap Y=\{z_i\}$.
Then for every $b\in K_p$ we have
\begin{equation}\label{eq:rel}
|\psi(b)|\leq C_\mu D_\psi\bigl(1+\log(1+\iota(\mu,b\mu))\bigr).
\end{equation}
\end{proposition}

\begin{proof}
Join $p$ to the other punctures by arcs meeting only at $p$.
Denote their union by $E$. Let $c$ be a simple closed curve in
$S\setminus Y$ meeting $E$ transversely. Choose an edge of $E$
meeting $c$ and let $I$ be the segment from its endpoint $z_i\ne p$
to the first intersection $x$ with $c$.
Extend a thin collar of $c$ along $I$ around $z_i$ as in
Figure~\ref{fig:intersection}. This attaches a disc along a boundary
interval, so $c$ and the new boundary curve $c'$ bound an annulus
whose only puncture is $z_i$. The detour misses $E$ and $c'$ runs
parallel to $c$ elsewhere. Thus $\#(c'\cap E)=\#(c\cap E)-1$.

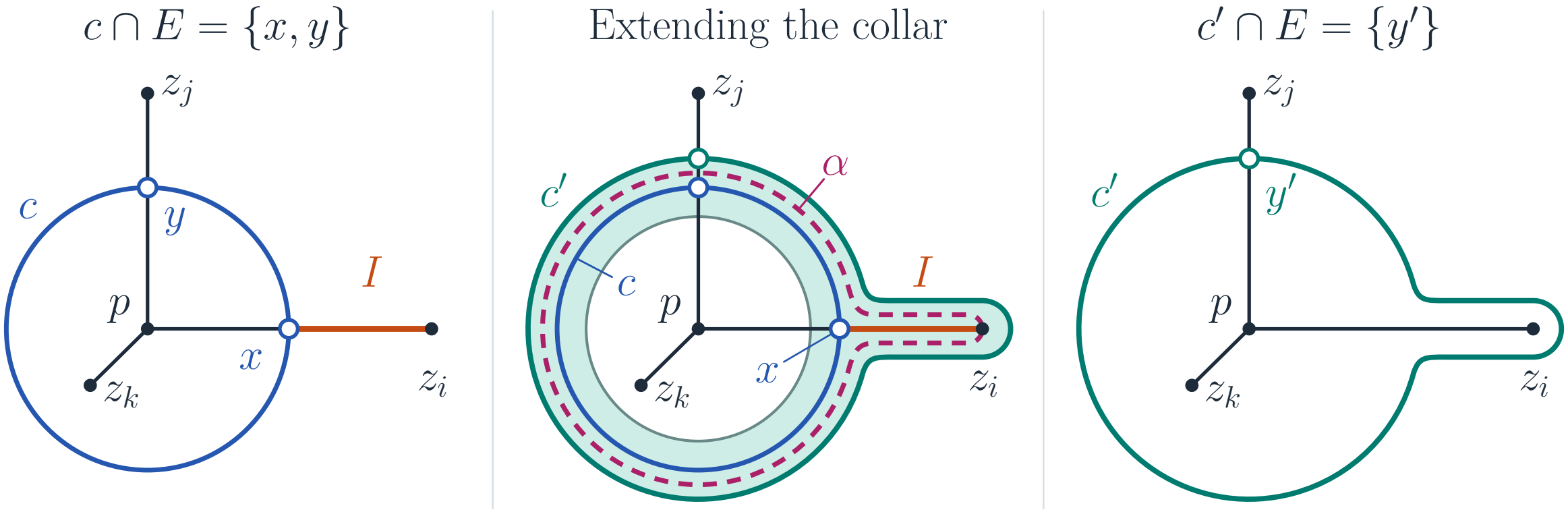
\begin{figure}[!ht]
\centering
\begingroup
\definecolor{ink}{HTML}{1D2B3A}
\definecolor{old}{HTML}{2557B0}
\definecolor{newcurve}{HTML}{007B6F}
\definecolor{corecurve}{HTML}{AB2068}
\definecolor{seg}{HTML}{C44B14}
\definecolor{tint}{HTML}{CEEDE6}
\definecolor{rim}{HTML}{688987}
\definecolor{ruleline}{HTML}{D1DCE1}
\resizebox{\linewidth}{!}{%
\begin{tikzpicture}[x=1cm,y=1cm,line cap=round,line join=round,
  text=ink,font=\fontsize{16}{18}\selectfont,
  lab/.style={inner sep=1pt},original/.style={old,line width=1.7pt},
  changed/.style={newcurve,line width=1.9pt},
  graph/.style={draw=ink,line width=1.28pt},
  crossing/.style={circle,inner sep=0pt,minimum size=6.5pt,fill=white,line width=1.35pt}]
\def\outerboundary{(15:2.17) arc[start angle=15,end angle=345,radius=2.17]
 .. controls (2.165,-.35) and (2.26,-.36) .. (2.51,-.36)
 -- (3.62,-.36) arc[start angle=-90,end angle=90,radius=.36]
 -- (2.51,.36) .. controls (2.26,.36) and (2.165,.35) .. (15:2.17) -- cycle}
\foreach \s in {0,1,2}{
\begin{scope}[shift={({7.02*\s},0)}]
\ifnum\s<2
 \draw[ruleline,line width=.55pt] (4.4,-2.29)--(4.4,4.05);
\fi
\ifcase\s
 \node at (.89,3.83) {$c\cap E=\{x,y\}$};
 \draw[original] (0,0) circle (1.8);
 \node[lab,text=old] at (-1.53,1.53) {$c$};
\or
 \node at (.89,3.83) {Extending the collar};
 \fill[tint,even odd rule] \outerboundary (0,0) circle (1.43);
 \draw[draw=rim,line width=1pt] (0,0) circle (1.43);
 \draw[changed] \outerboundary;
 \draw[original] (0,0) circle (1.8);
 \draw[corecurve,line width=1.75pt,line cap=butt,
       dash pattern=on 5.1pt off 3.75pt]
   (3.62,0) arc[start angle=0,end angle=90,radius=.18]
   -- (2.34,.18) .. controls (2.105,.18) and (2.007,.18) .. (15:1.985)
   arc[start angle=15,end angle=345,radius=1.985]
   .. controls (2.007,-.18) and (2.105,-.18) .. (2.34,-.18)
   -- (3.44,-.18) arc[start angle=-90,end angle=0,radius=.18] -- cycle;
 \draw[corecurve,line width=.75pt] (50:1.985)--(50:2.49);
 \node[lab,text=corecurve] at (50:2.72) {$\alpha$};
 \node[lab,text=old] at (-.92,0.55) {$c$};
 \draw[old,line width=.7pt] (-1.10,.66)--(150:1.79);
 \node[lab,text=newcurve] at (-1.84,1.77) {$c'$};
\or
 \node at (.89,3.83) {$c'\cap E=\{y'\}$};
 \draw[changed] \outerboundary;
 \node[lab,text=newcurve] at (-1.84,1.77) {$c'$};
\fi
\draw[graph] (0,3)--(0,0)--(3.62,0) (0,0)--(-.73,-.72);
\ifnum\s<2
 \draw[seg,line width=2.15pt] (1.8,0)--(3.62,0);
 \node[lab,text=seg] at (2.86,.73) {$I$};
\fi
\foreach \x/\y in {0/0,0/3,3.62/0,-.73/-.72}{
 \fill[ink] (\x,\y) circle (2.4pt);
}
\node[lab] at (-.36,.25) {$p$};
\node[lab] at (.39,3.03) {$z_j$};
\node[lab] at (-.33,-.84) {$z_k$};
\node[lab] at (3.64,-.7) {$z_i$};
\ifcase\s
 \node[crossing,draw=old] at (0,1.8) {};
 \node[crossing,draw=old] at (1.8,0) {};
 \node[lab,text=old] at (.35,1.37) {$y$};
 \node[lab,text=old] at (1.32,-.39) {$x$};
\or
 \node[crossing,draw=old] at (1.8,0) {};
 \node[crossing,draw=old] at (0,1.80) {};
 \node[crossing,draw=newcurve] at (0,2.17) {};
 \node[lab,text=old] at (.88,-.56) {$x$};
 \draw[old,line width=.65pt] (1.09,-.42)--(1.705,-.06);
\or
 \node[crossing,draw=newcurve] at (0,2.17) {};
 \node[lab,text=newcurve] at (.41,1.72) {$y'$};
\fi
\end{scope}
}
\end{tikzpicture}%
}%
\endgroup
\caption{The shaded region is a regular neighborhood of $c\cup I$
in $S$. The dashed curve $\alpha$ passes through $z_i$ in the annulus
bounded by $c$ and $c'$. The detour removes $x$ and replaces $y$ by $y'$.}
\label{fig:intersection}
\end{figure}

Fix representatives of the curves in $\mathcal D$ transverse to $E$.
Write $b_0=b$ as in \eqref{eq:twistword} and put
$$
A=\max_{c\in\mathcal D}\#(c\cap E),\qquad
m=\sum_{\ell=1}^N\#(c_\ell\cap E)\leq AN.
$$

If $m>0$, choose any $\ell$ with $c_\ell\cap E\ne\varnothing$.
Let $u$ and $v$ be the products before and after the $\ell$-th
factor, respectively. Put $c=c_\ell$ and $k=k_\ell$, so that
$b_0=uT_c^kv$. Construct $c'$ as above and put $b_1=uT_{c'}^kv$.
Since $c$ and $c'$ are disjoint,
$$
b_0b_1^{-1}=u(T_cT_{c'}^{-1})^ku^{-1}
=\bigl(u(T_cT_{c'}^{-1})u^{-1}\bigr)^k.
$$
In the annulus bounded by $c$ and $c'$, choose a simple closed
curve $\alpha$ through $z_i$ parallel to $c$ as in
Figure~\ref{fig:intersection}. Rotate the annulus by one full turn
along $\alpha$, gradually decreasing the rotation to zero near $c$
and $c'$. This moves $z_i$ once along $\alpha$ while fixing all
other punctures and produces opposite Dehn twists on the two sides
of $\alpha$. Thus, for a suitable orientation of $\alpha$,
$T_cT_{c'}^{-1}$ is the simple push of $z_i$ along $\alpha$
\cite[Fact~4.7]{FM}.

Since $u$ fixes every puncture, $b_0b_1^{-1}$
is the $k$-th power of the simple push of $z_i$ along $u(\alpha)$
\cite[Fact~4.8]{FM}.
Thus $b_0b_1^{-1}\in K_p$ and hence
$b_1\in K_p$. By hypothesis and homogeneity, $\psi(b_0b_1^{-1})=0$,
so applying the defect inequality to $b_0=(b_0b_1^{-1})b_1$ gives
$|\psi(b_0)-\psi(b_1)|\leq D_\psi$.
Since $c'$ is transverse to $E$, we can repeat this step even if
$c'\notin\mathcal D$. Each step removes one intersection, so after
$m$ steps all curves are disjoint from $E$. Denote by $b_j\in K_p$
the product after $j$ steps. Summing the estimates gives
$$
|\psi(b)-\psi(b_m)|\leq
\sum_{j=0}^{m-1}|\psi(b_j)-\psi(b_{j+1})|
\leq mD_\psi\leq AN D_\psi.
$$

It remains to show that $\psi(b_m)=0$. Choose a closed disc
neighborhood $U$ of the tree $E$ disjoint from the curves defining
$b_m$. The same product of twists defines
$\widetilde b_m\in\MCG(S\setminus\operatorname{int}(U),\partial U)$,
where $\partial U$ is fixed pointwise. Extending by the identity on
$U$ and retaining all punctures of $Y$ gives $b_m$. Capping with
$(U,p)$ retains only $p$ and hence sends $\widetilde b_m$ to
$\pi_p(b_m)=1$ since $b_m\in K_p$.
For $g=0$, $S\setminus\operatorname{int}(U)$ is an unpunctured disc,
so $\widetilde b_m=1$ by \cite[Lemma~2.1]{FM} and hence $b_m=1$.
For $g>0$, the capping exact sequence \cite[Proposition~3.19]{FM}
implies that $\widetilde b_m$, and hence $b_m$, is a power of
$T_{\partial U}$.

Choose nested circles $a_1,\ldots,a_{|Y|}=\partial U$
in $U$ so that $a_s$ encloses $p$ and exactly $s-1$ other punctures.
Since $T_{a_1}=1$,
$$
T_{\partial U}=\prod_{s=2}^{|Y|}(T_{a_s}T_{a_{s-1}}^{-1}).
$$
The factors are commuting simple pushes \cite[Fact~4.7]{FM}.
With the punctures numbered from $p$ outwards, they correspond
to $\eta_{s,|Y|}^{\pm1}$ in $B_{|Y|}(U)$. Thus $\psi(T_{\partial U})=0$
by additivity on commuting elements, and $\psi(b_m)=0$ by homogeneity.
Hence $|\psi(b)|\leq AN D_\psi$, and \eqref{eq:rel} follows from
\eqref{eq:twistword} since $A$ is independent of $b$.
\end{proof}

\subsection{The entropy estimate}\label{subsec:entropy}

We follow \cite[Subsection~5.A]{BM}. By Subsection~\ref{subsec:birman},
$\psi$ satisfies the hypotheses of Proposition~\ref{prop:relative}
and $D_\psi\leq D_q$. Fix once and for all $p_0\in Y_0\subset S$ with $|Y_0|=|Y|$
and a system of curves $\mu_0$ in $S\setminus Y_0$ as in
Lemma~\ref{lem:intersection}. Given $f$, choose an orientation-preserving
diffeomorphism $h_0$ taking $(Y_0,p_0)$ to $(Y,p)$ and put
$\mu=h_0(\mu_0)$.

Conjugation by $h_0$ identifies $K_{p_0}$ with $K_p$ and sends
simple pushes to simple pushes. Thus the quasimorphism
$\psi_0(a)=\psi(h_0ah_0^{-1})$ on $K_{p_0}$ vanishes on simple
pushes and $D_{\psi_0}=D_\psi$. By \eqref{eq:rel}, for every
$b\in K_p$ we have
\begin{align*}
 |\psi(b)|&=|\psi_0(h_0^{-1}bh_0)|
 \leq C_{\mu_0}D_\psi
 \bigl(1+\log(1+\iota(\mu_0,h_0^{-1}bh_0\mu_0))\bigr)\\
 &=C_{\mu_0}D_\psi\bigl(1+\log(1+\iota(\mu,b\mu))\bigr),
\end{align*}
where the last equality follows from invariance of geometric
intersection numbers under diffeomorphisms. Thus \eqref{eq:rel}
holds with $C_{\Sigma,n}=C_{\mu_0}$ independent of $f$.

For almost every $x\in\Omega_n$ the limit in \eqref{eq:transfer}
exists. By \eqref{eq:closing} and \eqref{eq:lift} we may compute
it along a sequence $m_j\to\infty$ such that
$$
 f^{m_j}(x)\to x,\qquad
 q(\gamma(f^{m_j},x))=
 \psi\bigl([h_{f^{m_j}(x)}^{-1}\circ f^{m_j}\circ h_x]\bigr).
$$

Fix a Riemannian metric on $S$ and smooth representatives of the
curves in $\mu$. Denote by $l(\beta)$ the length of a curve $\beta$.
For every $\varepsilon>0$ and all sufficiently large $j$ we have
$$
\iota\bigl(\mu,[h_{f^{m_j}(x)}^{-1}\circ f^{m_j}\circ h_x]\mu\bigr)
\leq C_x\max_{\beta\in\mu}l\bigl(f^{m_j}(h_x(\beta))\bigr)
\leq C_x\,2^{m_j(h(f)+\varepsilon)},
$$
where $C_x$ is independent of $j$. Indeed, the first inequality follows from \cite[Lemma~3.2]{BM},
since $\mu$ is finite and the derivatives of $h_{f^{m_j}(x)}^{-1}$
are uniformly bounded by $C^1$-convergence to $h_x^{-1}$.
For the four-punctured sphere we apply the lemma after adding a
fifth puncture outside the curves in $\mu$ and their images for all
$j$. This is possible since a countable union of smooth curves has
area zero. Filling in this puncture cannot increase geometric
intersection numbers. The second inequality follows from Yomdin's theorem
\cite[Theorem~1.4]{Yomdin} applied to the finitely many fixed
curves $h_x(\beta)$, $\beta\in\mu$. For $\Sigma=D$ the extension
of $f$ by the identity to $S^2$ has the same entropy as $f$
\cite[Chapter~7]{Walters}.

Hence by \eqref{eq:rel},
\begin{align*}
 \frac{|q(\gamma(f^{m_j},x))|}{m_j}
 &\leq C_{\Sigma,n}D_q
 \frac{1+\log\bigl(1+C_x\,2^{m_j(h(f)+\varepsilon)}\bigr)}{m_j}\\
 &\leq C_{\Sigma,n}D_q\left(h(f)+\varepsilon+
 \frac{1+\log(1+C_x)}{m_j}\right).
\end{align*}
Letting $j\to\infty$ and then $\varepsilon\to0$, we obtain
$$
 \lim_{m\to\infty}\frac{|q(\gamma(f^m,x))|}{m}
 \leq C_{\Sigma,n}D_q\,h(f).
$$
Integrating over $X$ and using \eqref{eq:transfer} and
$\omega^n(X)=1$, we get
$$
 |\GG_n(q)(f)|\leq C_{\Sigma,n}D_q\,h(f).
$$
This proves \textup{(ii)} for $\Diff_0(\Sigma,\omega)$.

\subsection{The Hamiltonian case}\label{subsec:ham}

Suppose that $\GG_n(q)$ vanishes on all autonomous Hamiltonian
diffeomorphisms. For the disc, the sphere and the torus the result
follows from Lemma~\ref{lem:sep} and Subsection~\ref{subsec:entropy}.
Let $g>1$. We consider $\GG_n(q)$ on $\Diff_0(\Sigma_g,\omega)$.
By Lemma~\ref{lem:sep} we may put $w(c)=0$ if $c$ separates.
We claim that $w(c)=\ell([c])$ for some $\ell\in H^1(\Sigma_g;\R)$
and every oriented simple closed curve $c$.

By an oriented multicurve we mean a finite union of pairwise
disjoint oriented simple closed curves, allowing parallel copies.
Let $C$ be such a multicurve with $[C]=0$. For each component
$c$ of $C$ choose the time-one map $f_c$ of Lemma~\ref{lem:annulus}
with $\int_I v(t)\,dt=1$, using pairwise disjoint annuli.
Let $Y_C$ be the sum of the generating vector fields. Since the level
circles in each annulus are homologous to its core, for every closed
one-form $\alpha$ we have
$$
 \int_{\Sigma_g}\alpha\wedge\iota_{Y_C}\omega
 =\int_{\Sigma_g}\alpha(Y_C)\,\omega
 =\sum_{c\subset C}\int_c\alpha=0.
$$
Thus $\iota_{Y_C}\omega$ is exact by Poincar\'e duality. The maps $f_c$
commute and their product is the time-one map of $Y_C$. Hence by
\textup{(i)} and Lemma~\ref{lem:annulus},
$$
 0=\GG_n(q)\Bigl(\prod_{c\subset C}f_c\Bigr)
 =\sum_{c\subset C}\GG_n(q)(f_c)=n\sum_{c\subset C}w(c).
$$

Every $x\in H_1(\Sigma_g;\Z)$ can be represented by an oriented
multicurve $C$, for instance by smoothing the crossings of
an oriented representative. Put $\ell(x)=\sum_{c\subset C}w(c)$.
If $C'$ is another such multicurve disjoint from $C$, the two sums
agree by the above equality applied to $C\cup(-C')$, since
$w(-c)=-w(c)$. By \cite[Theorem~1.1]{HQ}, any two representatives
of $x$ can be joined by a sequence of representatives of $x$ with
consecutive terms disjoint. Thus $\ell$ is well defined.

Suppose that the algebraic intersection number $x\cdot y$ is zero.
The group
$L=(\R x+\R y)\cap H_1(\Sigma_g;\Z)$ is an isotropic direct summand,
since $H_1(\Sigma_g;\Z)/L$ is torsion-free. By
\cite[Theorem~2]{Edmonds}, $L$ has a basis represented by disjoint
simple closed curves. Taking oriented parallel copies of these
curves gives disjoint representatives of $x$ and $y$. Their union
represents $x+y$, so $\ell(x+y)=\ell(x)+\ell(y)$.

Since $g>1$, the argument of Entov and Polterovich
\cite[proof of Proposition~2.13]{EP} implies that $\ell$ is a
homomorphism. Their argument applies over $\Z$ as well, since
in a second handle one can realize any prescribed integer as
the algebraic intersection number of two integral homology classes.
Thus $\ell$ defines an element of $H^1(\Sigma_g;\R)$.
This proves the claim.

Let $\beta_1,\ldots,\beta_n$ be the strands of a representative of
$b\in B_n(\Sigma_g)$. Since their endpoints are a permutation of
their initial points, $\sum_{i=1}^n\beta_i$ is a $1$-cycle.
A braid homotopy sweeps out a $2$-chain whose boundary is the
difference of the two cycles. Hence their homology class $[b]$ is
well defined, and $[bb']=[b]+[b']$ by concatenation. Thus
$$
 q_0(b):=q(b)-\ell([b])
$$
defines a homogeneous quasimorphism on $B_n(\Sigma_g)$.
For every simple push $b$ along $c$ we have $[b]=[c]$, hence
$$
 q_0(b)=w(c)-\ell([c])=0.
$$

Denote by $\mathcal C_g:\Diff_0(\Sigma_g,\omega)\to H_1(\Sigma_g;\R)$
the Calabi homomorphism in the homology convention of
\cite[Subsection~2.A]{BiInv}. For a pure braid $b$ we have
$\ell([b])=\sum_{i=1}^n\ell([\beta_i])$. For $f\in\Diff_0(\Sigma_g,\omega)$,
each strand contributes $\ell(\mathcal C_g(f))$ by \eqref{eq:forget}
and the definition of $\mathcal C_g$. Hence
$$
 \GG_n(q_0)(f)=\GG_n(q)(f)-n\ell(\mathcal C_g(f)).
$$
Since $\Ham(\Sigma_g,\omega)=\ker\mathcal C_g$
\cite[proof of Corollary~2.3]{BiInv}, the two quasimorphisms agree
on $\Ham(\Sigma_g,\omega)$. Applying Subsection~\ref{subsec:entropy}
to $q_0$ proves \textup{(ii)}.\hfill$\square$

\section{Proofs of the corollaries}
\subsection{Proof of Corollary~\ref{cor:pushes}}
\textup{(i)} Necessity follows from Lemma~\ref{lem:sep}, since every
simple closed curve on the disc or the sphere is separating.
Conversely, if $q$ vanishes on every simple push, then $\GG_n(q)$
is Lipschitz with respect to the topological entropy by
Subsection~\ref{subsec:entropy}. Now apply Theorem~\ref{thm:main}.
For the disc the sufficiency of the condition $q(\eta_{i,n})=0$,
$2\leq i\leq n$, also follows from
\cite[Theorems~4.5 and~4.10]{Braid} and the $C^1$-density of
Morse-type Hamiltonians, see \cite[proof of Theorem~2.3]{BK}.

\textup{(ii)} Necessity was proved in Subsection~\ref{subsec:ham}.
Conversely, let $\ell$ be as in \textup{(ii)} and put
$q_0(b)=q(b)-\ell([b])$. For a simple push $b$ along $c$ we have
$[b]=[c]$, so $q_0(b)=0$. By \textup{(i)}, $\GG_n(q_0)$ vanishes
on all autonomous diffeomorphisms in $\Diff_0(\Sigma_g,\omega)$.
Since $q-q_0$ is a homomorphism, $\GG_n(q_0)=\GG_n(q)$ on
$\Ham(\Sigma_g,\omega)$ by Section~\ref{sec:gg}.\hfill$\square$

\subsection{Proof of Corollary~\ref{cor:BG}}

Fix a hyperbolic metric on $\Sigma_g$ and put
$\Gamma=\pi_1(\Sigma_g,z)$. For $a\in\Gamma$ let $c_a$ be the
oriented closed geodesic in the free homotopy class of $a$, counted
with multiplicity, where $c_1$ is the constant loop. By
\cite[Subsection~2.3.1 and Corollary~2.59]{scl}, the homogeneous
Barge--Ghys quasimorphism associated to $\alpha\in\Omega^1(\Sigma_g)$
satisfies
$$
 q_\alpha(a)=\int_{c_a}\alpha,\qquad
 D_{q_\alpha}\leq 2\pi\|d\alpha\|_\infty.
$$

By \cite[Theorem~I]{BirmanSeries}, there exists an open disc
$U\subset\Sigma_g$ disjoint from all simple closed geodesics.
Compare with the proof of the many fellows property in \cite{BMAut}.
Extend forms in $\Omega_c^1(U)$ by zero to $\Sigma_g$ and put
$$
 V=\{\GG_1(q_\alpha):\alpha\in\Omega_c^1(U)\}
 \subset Q(\mathcal T_{\Sigma_g}).
$$
This is a vector space by linearity in $\alpha$.
Since the geodesic representative of a nontrivial simple closed
curve is simple \cite[Proposition~1.6]{FM}, $q_\alpha$ vanishes on
every simple push for $\alpha\in\Omega_c^1(U)$. Hence by
Subsection~\ref{subsec:entropy}, for every $f\in\mathcal T_{\Sigma_g}$,
$$
 |\GG_1(q_\alpha)(f)|
 \leq C_{\Sigma_g,1}D_{q_\alpha}h(f)
 \leq 2\pi C_{\Sigma_g,1}\|d\alpha\|_\infty\,h(f).
$$

By Section~\ref{sec:gg} and \cite[Subsubsection~2.A.2]{BrSh},
for every $q\in Q(\Gamma)$ we have
\begin{equation}\label{eq:periods}
 \left.\GG_1(q)\right|_{\Ham(\Sigma_g,\omega)}=0
 \quad\Longleftrightarrow\quad q\in\operatorname{Hom}(\Gamma,\R).
\end{equation}
For $q=q_\alpha$ this is equivalent to $d\alpha=0$. Indeed,
if $q_\alpha$ is a homomorphism, choose a closed one-form
$\beta$ representing the corresponding cohomology class. Then
$\alpha-\beta$ integrates to zero over every closed geodesic and
is exact by \cite[Th\'eor\`eme~3.3]{BG}. The converse is immediate.

Choose nonclosed one-forms $\alpha_i$, $i\geq1$, supported in
pairwise disjoint subdiscs of $U$. Since the forms $d\alpha_i$
are linearly independent, so are the restrictions of
$\GG_1(q_{\alpha_i})$ to $\Ham(\Sigma_g,\omega)$.

Let $h\in\Diff(\Sigma_g,\omega)$ and let $h_*$ be the automorphism
of $\Gamma$ induced by $h$ using a path $c$ from $z$ to $h(z)$,
i.e., $h_*([\eta])=[c^{-1}*(h\circ\eta)*c]$.
For $q\in Q(\Gamma)$ and $f\in\Diff_0(\Sigma_g,\omega)$ we have
$$
 \GG_1(q)(hfh^{-1})=\GG_1(q\circ h_*)(f).
$$
Indeed, for the isotopy $hf_th^{-1}$ choose the closing paths
$a_{h(x)}=(h\circ s_x)*c$. Then
$\gamma_a(hf^mh^{-1},h(x))=h_*(\gamma(f^m,x))$.
Now apply \eqref{eq:transfer} and \eqref{eq:closing} and change
variables $y=h(x)$.

Suppose that for some $\alpha\in\Omega^1(\Sigma_g)$ the restriction
of $\GG_1(q_\alpha)$ to $\Ham(\Sigma_g,\omega)$ extends to a
quasimorphism on $\Diff(\Sigma_g,\omega)$. Homogenizing the extension
\cite[Lemma~2.21]{scl} and using conjugation invariance, we obtain
$\GG_1(q_\alpha\circ h_*)=\GG_1(q_\alpha)$ on $\Ham(\Sigma_g,\omega)$.
Hence by \eqref{eq:periods},
$$
 q_\alpha\circ h_*-q_\alpha\in\operatorname{Hom}(\Gamma,\R)
 \qquad\text{for every }h\in\Diff(\Sigma_g,\omega).
$$

By Moser's theorem \cite{Moser} and the Dehn--Nielsen--Baer theorem
\cite[Theorem~8.1]{FM}, the outer automorphisms induced by such $h$
form a subgroup of index two in $\operatorname{Out}(\Gamma)$.
Fix $\tau\in\Aut(\Gamma)$ representing the other coset.
For every $\varphi\in\Aut(\Gamma)$ either $\varphi$ or
$\varphi\circ\tau^{-1}$ differs from some $h_*$ by an inner
automorphism. Since $q_\alpha$ is conjugation invariant, in the
first case $q_\alpha\circ\varphi-q_\alpha$ is a homomorphism.
In the second case $q_\alpha\circ\varphi\circ\tau^{-1}-q_\alpha$
is a homomorphism, hence so is
$q_\alpha\circ\varphi-q_\alpha\circ\tau$.

Thus the $\Aut(\Gamma)$-orbit of $q_\alpha$ lies in the
finite-dimensional space
$$
 \R q_\alpha+\R(q_\alpha\circ\tau)+\operatorname{Hom}(\Gamma,\R).
$$
The span of this orbit is a finite-dimensional $\Aut(\Gamma)$-invariant
subspace of the space generated by de Rham quasimorphisms. Hence it
consists of homomorphisms by \cite[Theorem~1]{BBCM}. In particular,
$q_\alpha$ is a homomorphism.

Suppose now that some nonzero $\GG_1(q_\alpha)\in V$ extends to
$\Diff(\Sigma_g,\omega)$. Then its restriction to $\Ham(\Sigma_g,\omega)$
also extends, so by the above argument $q_\alpha$ is a homomorphism.
Since $\alpha\in\Omega_c^1(U)$, $q_\alpha$ vanishes on every simple
loop. These loops generate $\Gamma$, hence $q_\alpha=0$ and therefore
$\GG_1(q_\alpha)=0$, a contradiction. Since every element of $Q_{\mathrm{BF}}(\mathcal T_{\Sigma_g})$
extends to $\Diff(\Sigma_g,\omega)$, we conclude that
$V\cap Q_{\mathrm{BF}}(\mathcal T_{\Sigma_g})=\{0\}$.\hfill$\square$

\begin{remark}
By the above proof and \eqref{eq:periods}, the restriction of
$\GG_1(q_\alpha)$ to $\Ham(\Sigma_g,\omega)$ extends to
$\Diff(\Sigma_g,\omega)$ if and only if $\alpha$ is closed.
In this case the restriction is zero and hence extends by zero.

On $\Diff_0(\Sigma_g,\omega)$ the quasimorphism $\GG_1(q_\alpha)$
extends to $\Diff(\Sigma_g,\omega)$ if and only if $\alpha$ is exact.
Indeed, if $\alpha$ is exact, then $q_\alpha=0$. If $\alpha$ is
closed but nonexact, then by Subsection~\ref{subsec:ham},
$$
 \GG_1(q_\alpha)=[\alpha]\circ\mathcal C_g
$$
is a nonzero homomorphism. Indeed, choose a simple closed curve
$c$ with $\int_c\alpha\ne0$ and apply Lemma~\ref{lem:annulus} with
$\int_I v(t)\,dt=1$. Choose $h\in\Diff(\Sigma_g,\omega)$
inducing $-\id$ on $H_1(\Sigma_g;\Z)$
\cite[Theorem~6.4]{FM}, \cite{Moser}. Since
$q_\alpha\circ h_*=-q_\alpha$, conjugation by $h$ changes the sign
of $\GG_1(q_\alpha)$. This contradicts conjugation invariance of
the homogenization of any extension.
\end{remark}

\bibliographystyle{abbrv}
\bibliography{GG_Autonomous_Entropy}

\end{document}